\documentclass[reqno,a4paper,11pt]{amsart}

\usepackage[english]{babel}
\usepackage{latexsym,amsmath,amsthm, mathtools}
\usepackage{amsfonts,xcolor}
\usepackage{graphicx}
\usepackage[colorlinks=true, allcolors=blue]{hyperref}
\usepackage{comment}
\usepackage{fullpage,cleveref,amssymb,ifthen,thmtools,tikz,bbm}
\usepackage{thm-restate}
\usepackage[shortlabels]{enumitem}

\usepackage[backend=biber,giveninits=true,doi=false,url=false,isbn=false,style=trad-plain,hyperref,date=year]{biblatex}
\bibliography{references}

\newtheorem{theorem}{Theorem}[section]

\newtheorem{corollary}[theorem]{Corollary}
\newtheorem{lemma}[theorem]{Lemma}

\newtheorem{example}[theorem]{Example}

\providecommand\given{\nonscript\:\ifthenelse{\equal{\delimsize}{}}{\big\vert}{\delimsize\vert}\nonscript\:\mathopen{}}
\let\Pr\undefined
\DeclarePairedDelimiterXPP\Pr[1]{\mathbb{P}}(){}{#1}
\DeclarePairedDelimiterXPP\Ex[1]{\mathbb{E}}{[}{]}{}{#1}

\title{\vspace{-1.5cm}Cartesian products of high dimension are Hamiltonian}
\author{%
Anna Geisler}

\address{Institute of Discrete Mathematics, Graz University of Technology, Steyrergasse 30, 8010 Graz, Austria, email: geisler@math.tugraz.at}
\begin{document}

\maketitle

\begin{abstract}
    Taking the Cartesian product of two graphs preserves many graph properties, such as being connected, regular or bipartite. Moreover, in a Cartesian product with sufficiently many factors, other desired properties emerge.  
    We give a sufficient condition for Hamiltonicity of the Cartesian product of regular graphs. Indeed, if the dimension is large enough with respect to the size of the base graphs, then the product contains a Hamilton cycle.
\end{abstract}

\section{Introduction}

\subsection{Motivation and Background}
A graph is called Hamiltonian if it contains a cycle visiting each vertex exactly once. Sufficient conditions for Hamiltonicity are known in different settings. The classical result by Dirac asserts that any graph on $n$ vertices with minimum degree at least $n/2$ contains a Hamilton cycle \cite{dirac1952some}. Further sufficient Dirac-type results on the degree sequence guaranteeing Hamiltonicity may be found, for example, in the work of Ore \cite{ore1960note}, P{\'o}sa \cite{posa1962theorem}, Bondy \cite{bondy1971large} or Chv{\'a}tal \cite{chvatal1972hamilton}. Apart from the degree sequence, other sufficient conditions on a graph guaranteeing the existence of a Hamilton cycle are known, see, e.g., \cite{chvatal1972note}. In this paper we show a sufficient condition for Hamiltonicity of product graphs of high dimension.

We study the Cartesian product of graphs, which arises naturally in many contexts. 
Given two graphs $H_1=(V_1,E_1)$ and $H_2=(V_2,E_2)$, the \textit{(Cartesian) product} $H=H_1\square H_2$ is the graph on vertex set $V_1\times V_2$, where for $u_1,v_1\in V_1$ and $u_2,v_2\in V_2$,
\begin{align*}
    \{(u_1,u_2),(v_1,v_2)\}\in E(H) \text{ if either }& u_1=v_1 \text{ and } \{u_2,v_2\}\in E(H_2)\\
    \text{ or } &u_2=v_2 \text{ and } \{u_1,v_1\}\in E(H_1).
\end{align*}
\noindent More generally, given $t$ graphs, $H_1,\ldots, H_t$, their Cartesian product $G=\square_{i=1}^t H_i$ is the graph with vertex set
\begin{align*}
    V\coloneqq \left\{v=(v_1,\ldots, v_t)\colon v_i\in V(H_i)\text{ for all } i\in \{1,\ldots,t\}\right\},
\end{align*}
and edge set
\begin{align*}
  E \coloneqq \left\{uv \colon \begin{array}{l} \text{there is some } i\in \{1,\ldots,t\} \text{ such that }  u_j=v_j\\
    \text{for all } j \neq i \text{ and } \{u_i,v_i\}\in E\left(H_i\right) \end{array}\right\}.
\end{align*}
We call $H_1,H_2,\ldots, H_t$ the \textit{base graphs} and $t$ the \textit{dimension} of the resulting product graph $G$. Furthermore, we write $[t]=\{1,\ldots,t\}$.

Many commonly studied graphs do in fact arise as Cartesian products -- the hypercube is the product of single edges, Hamming graphs are the product of complete graphs, tori are the product of cycles and grids are the product of paths.
For a detailed coverage of Cartesian product graphs and other related structures we refer the reader to \cite{HIK11,imrich2008topics}.

The Cartesian product preserves many properties of the base graphs, see for example \cite{chiue1999connectivity,xu2006connectivity}. For instance, if all base graphs are regular, connected, or bipartite, then so is their product. If at least one of the base graphs contains a perfect matching, then their product does (see \Cref{lem:pm_preserved}).
On the other hand, certain properties start showing up when repeatedly applying the Cartesian product, even if these properties are not present in any of the base graphs.

A first example is vertex-expansion: Any bipartite product graph of sufficiently high dimension exhibits good vertex-expansion properties if the base graphs are regular, see \cite[Theorem 1.2]{CGEK25}.
Looking at edge-expansion reveals a more complex picture: while the isoperimetric constant of a Cartesian product graph is tied closely to that of its base graphs, one can indeed observe that the edge-expansion of smaller sets in the product of regular graphs improves when the dimension is high, see \cite{BL91,DEKK24,DS24}.
Summarizing, no matter how poorly the base graphs might expand, taking the Cartesian product of sufficiently many regular base graphs guarantees good expansion in a suitable form.

Similarly, when the dimension increases, eventually a (nearly-)perfect matching emerges in the product of regular base graphs \cite{DiGe24}. That is, even if none of the (regular) base graphs contains a perfect matching, their Cartesian product of sufficiently high dimension contains a matching covering all but at most one vertex. This result is closely tied to the edge-expansion properties of product graphs mentioned above.
\begin{theorem}[Theorem 1 in \cite{DiGe24}] \label{thm:PM}
    For every constant $m \geq 2$, there exists a constant $T$ such that the following holds. If $t \geq T$ and for every $i\in [t]$, $H_i$ is a connected, regular graph with $2\leq|V(H_i)|\le m$, then $G=\square_{i=1}^t H_i$ has a (nearly-)perfect matching.
\end{theorem}

\subsection{Main result}

In this paper, we prove a corresponding statement concerning the existence of Hamilton cycles. That is, we show that the Cartesian product of regular graphs is Hamiltonian if the dimension is sufficiently large.

\begin{theorem} \label{thm:HC}
    For every constant $m \geq 2$, there exists a constant $T$ such that the following holds. If $t \geq T$ and for every $i\in [t]$, $H_i$ is a connected, regular graph with $2\leq|V(H_i)|\le m$, then $G=\square_{i=1}^t H_i$ has a Hamilton cycle.
\end{theorem}

Note that \Cref{thm:HC} is not true if we omit the regularity assumption.
\begin{example} \label{ex:stars}
    Let $s \geq 3$ and consider the Cartesian power of the star $K_{1, s}$, that is, let 
    \[G_t=\square_{i=1}^t K_{1,s}.
    \]
    Since $K_{1, s}$ is bipartite, $G_t$ is bipartite for any $t$. But no matter which $t$ we pick, this bipartition is never balanced and in particular, the graph $G_t$ does not even contain a (nearly-)perfect matching. Thus, there cannot be a Hamilton cycle.
\end{example}
For a more detailed discussion of \Cref{ex:stars} see \cite{DiGe24}.

Furthermore -- in contrast to perfect matchings -- the existence of a Hamilton cycle in one factor does not imply that there is a Hamilton cycle in the product.

\begin{example} \label{ex:Hamilton-not-preserved}
Let $H_1=K_3$ and $H_2= K_{1, 4}$ and consider $H=H_1 \square H_2$. Even though $H_1$ contains a Hamilton cycle, $H$ does not: This is witnessed by three vertices in $H$ (corresponding to the center of the star in $H_2$) whose deletion produces four connected components.
\end{example}

Indeed, characterizing graphs such that their Cartesian product is Hamiltonian is an intriguing question and we highlight some recent results, which have partly inspired this work. In \cite{CFL09} Čada, Flandrin and Li study the Cartesian product of a graph $G$ with paths, cycles and cliques and give sufficient conditions for its Hamiltonicity (see \Cref{lem:walktimescycle} here). 
Another line of work treats the Cartesian product of a graph $G$ with a path. It turns out that if the path is long enough and $G$ contains a perfect matching or a $\{P_2, P_3\}$-path factor, then the product is Hamiltonian \cite{kao2021relation}. Subsequent work explicitly designed constructions under related assumptions for which the product graph is not Hamiltonian \cite{ladinek2026hamiltonicity,LVES24}.

\subsection{Proof strategy}
In order to prove \Cref{thm:HC} we use the existence of perfect matchings from \Cref{thm:PM} in products of high dimension and explicitly construct a Hamilton cycle in even larger dimension. The first step is to ensure that the product of a large collection of base graphs necessarily contains a cycle factor. Subsequently, we aim to merge the cycles in such a cycle factor when more and more base graphs are considered in the product. The crucial part is thus to reduce the number of cycles in the cycle factor when the dimension increases. Towards this, we give an explicit construction showing that the product of any connected graph with a sufficiently large cycle contains a Hamilton cycle (\Cref{lem:walktimescycle}). A strengthening of this statement (\Cref{lem:walktimesfactor}) allows us to reduce the number of cycles in a cycle factor when adding more base graphs to the product, proving \Cref{thm:HC}.

\subsection{Structure of the paper}
The paper is structured as follows. In \Cref{sec:warm-up} we introduce some notation and basic definitions before proving basic facts about Cartesian products as a warm-up. Then in \Cref{sec:proof} we turn to the construction of a Hamilton cycle leading to the proof of \Cref{thm:HC}. Finally, we discuss our results and future directions in \Cref{sec:discussion}.

\section{Warm-up} \label{sec:warm-up}

\subsection{Preliminaries}
Given a graph $G=(V, E)$, a \emph{perfect matching} of $G$ is a set of edges $M \subseteq E$ such that any vertex $v \in V$ is contained in exactly one edge from $M$. A \emph{nearly-perfect} matching is a matching covering all but at most one vertex. A \emph{cycle} of length $k\geq 3$ in $G$ is a sequence of distinct vertices $v_1,...,v_k$ such that all edges of the form $\{v_i, v_{i+1}\}$ for $i \in \{1,...,k\}$ as well as $\{v_k, v_1\}$ are contained in $E$. A \emph{cycle factor} of $G$ is a family of cycles $\mathcal{C}$ in $G$ such that any vertex $v \in V$ is contained in exactly one cycle $C \in \mathcal{C}$. A \emph{Hamilton cycle} of $G$ is a cycle in $G$ that contains every vertex $v \in V$. A graph is \emph{Hamiltonian} if it contains a Hamilton cycle.
For a subset of vertices $S \subseteq V$, we write $N_G(S)$ for the external neighborhood of $S$ in $G$, i.e., the set of vertices $v \in V \setminus S$ such that there is an edge $e=\{uv\} \in E$ with $u \in S$.
We denote by $\Delta(G)$ the maximum degree in $G$.
For a more detailed introduction to graph theoretic notation and basics we refer the reader to \cite{DiestelBook}.

Throughout the paper we consider finite, undirected and simple graphs. As in the setting of \Cref{thm:HC} let $m \geq 2$ be a fixed integer and for $t \in \mathbb{N}$ and $i \in [t]$ let $d_i$ be a positive integer and $H_i$ be a connected, $d_i$-regular graph with $2 \leq |V(H_i)| \leq m$. We denote by $G=\square_{i=1}^t H_i$ the (Cartesian) product of these base graphs and write $n=|V(G)|$.

\subsection{Some properties of Cartesian products}

In order to construct a Hamilton cycle we crucially rely on the existence of perfect matchings as given in \Cref{thm:PM}. It is well-known that the Cartesian product preserves the existence of perfect matchings and we include a proof as a warm-up.
\begin{lemma} \label{lem:pm_preserved}
    Let $H_1, H_2$ be arbitrary graphs. Suppose that $H_1$ contains a perfect matching. Then $H_1 \square H_2$ contains a perfect matching.
\end{lemma}
\begin{proof}
    Let $M$ be a perfect matching in $H_1$.
    The vertices of $H_1 \square H_2$ are of the form $(v, w)$ with $v \in V(H_1)$ and $w \in V(H_2)$. 
    For every edge $\{v, v'\} \in E(H_1)$ and every vertex $w \in V(H_2)$, there is an edge $\{(v, w), (v', w)\}$ in $H_1 \square H_2$.
    
    Every vertex $v \in V(H_1)$ is covered by an edge $e=\{v, v'\} \in M$. Consider the following set of edges in $H_1 \square H_2$
    \[
    M'=\{\{(v, w), (v', w)\} \text{ for every } \{v, v'\} \in M \text{ and } w \in V(H_2)\}.
    \]
    The set $M'$ covers the vertices of $H_1 \square H_2$. Furthermore, the edges in $M'$ are disjoint in $H_1 \square H_2$, thus forming a perfect matching.
\end{proof}
Note that the matching $M'$ we construct in $H_1 \square H_2$ uses solely edges that originate directly from the matching $M$ in $H_1$, i.e., edges of the form $\{(v, w), (v', w)\}$ for ${v, v'} \in M$. Thus, we derive the following corollary.

\begin{corollary} \label{cor:twomatchings}
    Let $H_1, H_2$ be two graphs, each containing a perfect matching $M_1, M_2$, respectively. Then $H_1 \square H_2$ contains two edge-disjoint perfect matchings.
\end{corollary}

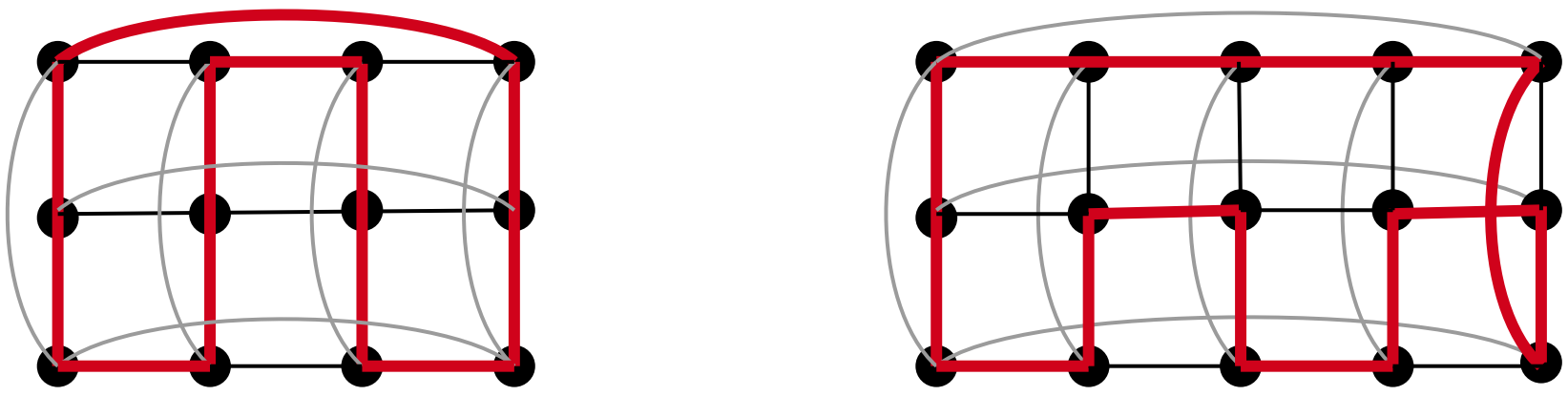
\begin{figure}
    \centering

\tikzset{every picture/.style={line width=0.75pt}} 
\begin{tikzpicture}[x=0.75pt,y=0.75pt,yscale=-1,xscale=1]

\draw  [fill={rgb, 255:red, 0; green, 0; blue, 0 }  ,fill opacity=1 ] (215,131) .. controls (215,128.24) and (217.24,126) .. (220,126) .. controls (222.76,126) and (225,128.24) .. (225,131) .. controls (225,133.76) and (222.76,136) .. (220,136) .. controls (217.24,136) and (215,133.76) .. (215,131) -- cycle ;
\draw  [fill={rgb, 255:red, 0; green, 0; blue, 0 }  ,fill opacity=1 ] (175,131) .. controls (175,128.24) and (177.24,126) .. (180,126) .. controls (182.76,126) and (185,128.24) .. (185,131) .. controls (185,133.76) and (182.76,136) .. (180,136) .. controls (177.24,136) and (175,133.76) .. (175,131) -- cycle ;
\draw  [fill={rgb, 255:red, 0; green, 0; blue, 0 }  ,fill opacity=1 ] (135,131) .. controls (135,128.24) and (137.24,126) .. (140,126) .. controls (142.76,126) and (145,128.24) .. (145,131) .. controls (145,133.76) and (142.76,136) .. (140,136) .. controls (137.24,136) and (135,133.76) .. (135,131) -- cycle ;
\draw  [fill={rgb, 255:red, 0; green, 0; blue, 0 }  ,fill opacity=1 ] (95,131) .. controls (95,128.24) and (97.24,126) .. (100,126) .. controls (102.76,126) and (105,128.24) .. (105,131) .. controls (105,133.76) and (102.76,136) .. (100,136) .. controls (97.24,136) and (95,133.76) .. (95,131) -- cycle ;
\draw  [fill={rgb, 255:red, 0; green, 0; blue, 0 }  ,fill opacity=1 ] (215,90) .. controls (215,87.24) and (217.24,85) .. (220,85) .. controls (222.76,85) and (225,87.24) .. (225,90) .. controls (225,92.76) and (222.76,95) .. (220,95) .. controls (217.24,95) and (215,92.76) .. (215,90) -- cycle ;
\draw  [fill={rgb, 255:red, 0; green, 0; blue, 0 }  ,fill opacity=1 ] (175,90) .. controls (175,87.24) and (177.24,85) .. (180,85) .. controls (182.76,85) and (185,87.24) .. (185,90) .. controls (185,92.76) and (182.76,95) .. (180,95) .. controls (177.24,95) and (175,92.76) .. (175,90) -- cycle ;
\draw  [fill={rgb, 255:red, 0; green, 0; blue, 0 }  ,fill opacity=1 ] (135,91) .. controls (135,88.24) and (137.24,86) .. (140,86) .. controls (142.76,86) and (145,88.24) .. (145,91) .. controls (145,93.76) and (142.76,96) .. (140,96) .. controls (137.24,96) and (135,93.76) .. (135,91) -- cycle ;
\draw  [fill={rgb, 255:red, 0; green, 0; blue, 0 }  ,fill opacity=1 ] (95,92) .. controls (95,89.24) and (97.24,87) .. (100,87) .. controls (102.76,87) and (105,89.24) .. (105,92) .. controls (105,94.76) and (102.76,97) .. (100,97) .. controls (97.24,97) and (95,94.76) .. (95,92) -- cycle ;
\draw  [fill={rgb, 255:red, 0; green, 0; blue, 0 }  ,fill opacity=1 ] (215,51) .. controls (215,48.24) and (217.24,46) .. (220,46) .. controls (222.76,46) and (225,48.24) .. (225,51) .. controls (225,53.76) and (222.76,56) .. (220,56) .. controls (217.24,56) and (215,53.76) .. (215,51) -- cycle ;
\draw  [fill={rgb, 255:red, 0; green, 0; blue, 0 }  ,fill opacity=1 ] (175,51) .. controls (175,48.24) and (177.24,46) .. (180,46) .. controls (182.76,46) and (185,48.24) .. (185,51) .. controls (185,53.76) and (182.76,56) .. (180,56) .. controls (177.24,56) and (175,53.76) .. (175,51) -- cycle ;
\draw  [fill={rgb, 255:red, 0; green, 0; blue, 0 }  ,fill opacity=1 ] (135,51) .. controls (135,48.24) and (137.24,46) .. (140,46) .. controls (142.76,46) and (145,48.24) .. (145,51) .. controls (145,53.76) and (142.76,56) .. (140,56) .. controls (137.24,56) and (135,53.76) .. (135,51) -- cycle ;
\draw  [fill={rgb, 255:red, 0; green, 0; blue, 0 }  ,fill opacity=1 ] (95,51) .. controls (95,48.24) and (97.24,46) .. (100,46) .. controls (102.76,46) and (105,48.24) .. (105,51) .. controls (105,53.76) and (102.76,56) .. (100,56) .. controls (97.24,56) and (95,53.76) .. (95,51) -- cycle ;
\draw [color={rgb, 255:red, 208; green, 2; blue, 27 }  ,draw opacity=1 ][line width=2.25]    (100,51) -- (100,131) ;
\draw    (100,91) -- (220,90) ;
\draw [color={rgb, 255:red, 208; green, 2; blue, 27 }  ,draw opacity=1 ][line width=2.25]    (140,51) -- (140,131) ;
\draw [color={rgb, 255:red, 208; green, 2; blue, 27 }  ,draw opacity=1 ][line width=2.25]    (180,51) -- (180,131) ;
\draw [color={rgb, 255:red, 208; green, 2; blue, 27 }  ,draw opacity=1 ][line width=2.25]    (220,51) -- (220,131) ;
\draw [color={rgb, 255:red, 208; green, 2; blue, 27 }  ,draw opacity=1 ][line width=2.25]    (100,51) .. controls (120.33,34) and (201.33,35) .. (220,51) ;
\draw [color={rgb, 255:red, 155; green, 155; blue, 155 }  ,draw opacity=1 ]   (100,90) .. controls (120.33,73) and (201.33,74) .. (220,90) ;
\draw [color={rgb, 255:red, 155; green, 155; blue, 155 }  ,draw opacity=1 ]   (100,131) .. controls (120.33,114) and (201.33,115) .. (220,131) ;
\draw [color={rgb, 255:red, 155; green, 155; blue, 155 }  ,draw opacity=1 ]   (100,51) .. controls (82.33,67) and (82.33,115) .. (100,131) ;
\draw [color={rgb, 255:red, 155; green, 155; blue, 155 }  ,draw opacity=1 ]   (140,51) .. controls (122.33,67) and (122.33,115) .. (140,131) ;
\draw [color={rgb, 255:red, 155; green, 155; blue, 155 }  ,draw opacity=1 ]   (180,51) .. controls (162.33,67) and (162.33,115) .. (180,131) ;
\draw [color={rgb, 255:red, 155; green, 155; blue, 155 }  ,draw opacity=1 ]   (220,51) .. controls (202.33,67) and (202.33,115) .. (220,131) ;
\draw [color={rgb, 255:red, 208; green, 2; blue, 27 }  ,draw opacity=1 ][line width=2.25]    (100,131) -- (140,131) ;
\draw    (140,131) -- (180,131) ;
\draw [color={rgb, 255:red, 208; green, 2; blue, 27 }  ,draw opacity=1 ][line width=2.25]    (180,131) -- (220,131) ;
\draw    (100,51) -- (140,51) ;
\draw [color={rgb, 255:red, 208; green, 2; blue, 27 }  ,draw opacity=1 ][line width=2.25]    (140,51) -- (180,51) ;
\draw    (180,51) -- (220,51) ;
\draw  [fill={rgb, 255:red, 0; green, 0; blue, 0 }  ,fill opacity=1 ] (446,131) .. controls (446,128.24) and (448.24,126) .. (451,126) .. controls (453.76,126) and (456,128.24) .. (456,131) .. controls (456,133.76) and (453.76,136) .. (451,136) .. controls (448.24,136) and (446,133.76) .. (446,131) -- cycle ;
\draw  [fill={rgb, 255:red, 0; green, 0; blue, 0 }  ,fill opacity=1 ] (406,131) .. controls (406,128.24) and (408.24,126) .. (411,126) .. controls (413.76,126) and (416,128.24) .. (416,131) .. controls (416,133.76) and (413.76,136) .. (411,136) .. controls (408.24,136) and (406,133.76) .. (406,131) -- cycle ;
\draw  [fill={rgb, 255:red, 0; green, 0; blue, 0 }  ,fill opacity=1 ] (366,131) .. controls (366,128.24) and (368.24,126) .. (371,126) .. controls (373.76,126) and (376,128.24) .. (376,131) .. controls (376,133.76) and (373.76,136) .. (371,136) .. controls (368.24,136) and (366,133.76) .. (366,131) -- cycle ;
\draw  [fill={rgb, 255:red, 0; green, 0; blue, 0 }  ,fill opacity=1 ] (326,131) .. controls (326,128.24) and (328.24,126) .. (331,126) .. controls (333.76,126) and (336,128.24) .. (336,131) .. controls (336,133.76) and (333.76,136) .. (331,136) .. controls (328.24,136) and (326,133.76) .. (326,131) -- cycle ;
\draw  [fill={rgb, 255:red, 0; green, 0; blue, 0 }  ,fill opacity=1 ] (446,90) .. controls (446,87.24) and (448.24,85) .. (451,85) .. controls (453.76,85) and (456,87.24) .. (456,90) .. controls (456,92.76) and (453.76,95) .. (451,95) .. controls (448.24,95) and (446,92.76) .. (446,90) -- cycle ;
\draw  [fill={rgb, 255:red, 0; green, 0; blue, 0 }  ,fill opacity=1 ] (406,90) .. controls (406,87.24) and (408.24,85) .. (411,85) .. controls (413.76,85) and (416,87.24) .. (416,90) .. controls (416,92.76) and (413.76,95) .. (411,95) .. controls (408.24,95) and (406,92.76) .. (406,90) -- cycle ;
\draw  [fill={rgb, 255:red, 0; green, 0; blue, 0 }  ,fill opacity=1 ] (366,91) .. controls (366,88.24) and (368.24,86) .. (371,86) .. controls (373.76,86) and (376,88.24) .. (376,91) .. controls (376,93.76) and (373.76,96) .. (371,96) .. controls (368.24,96) and (366,93.76) .. (366,91) -- cycle ;
\draw  [fill={rgb, 255:red, 0; green, 0; blue, 0 }  ,fill opacity=1 ] (326,92) .. controls (326,89.24) and (328.24,87) .. (331,87) .. controls (333.76,87) and (336,89.24) .. (336,92) .. controls (336,94.76) and (333.76,97) .. (331,97) .. controls (328.24,97) and (326,94.76) .. (326,92) -- cycle ;
\draw  [fill={rgb, 255:red, 0; green, 0; blue, 0 }  ,fill opacity=1 ] (446,51) .. controls (446,48.24) and (448.24,46) .. (451,46) .. controls (453.76,46) and (456,48.24) .. (456,51) .. controls (456,53.76) and (453.76,56) .. (451,56) .. controls (448.24,56) and (446,53.76) .. (446,51) -- cycle ;
\draw  [fill={rgb, 255:red, 0; green, 0; blue, 0 }  ,fill opacity=1 ] (406,51) .. controls (406,48.24) and (408.24,46) .. (411,46) .. controls (413.76,46) and (416,48.24) .. (416,51) .. controls (416,53.76) and (413.76,56) .. (411,56) .. controls (408.24,56) and (406,53.76) .. (406,51) -- cycle ;
\draw  [fill={rgb, 255:red, 0; green, 0; blue, 0 }  ,fill opacity=1 ] (366,51) .. controls (366,48.24) and (368.24,46) .. (371,46) .. controls (373.76,46) and (376,48.24) .. (376,51) .. controls (376,53.76) and (373.76,56) .. (371,56) .. controls (368.24,56) and (366,53.76) .. (366,51) -- cycle ;
\draw  [fill={rgb, 255:red, 0; green, 0; blue, 0 }  ,fill opacity=1 ] (326,51) .. controls (326,48.24) and (328.24,46) .. (331,46) .. controls (333.76,46) and (336,48.24) .. (336,51) .. controls (336,53.76) and (333.76,56) .. (331,56) .. controls (328.24,56) and (326,53.76) .. (326,51) -- cycle ;
\draw [color={rgb, 255:red, 208; green, 2; blue, 27 }  ,draw opacity=1 ][line width=2.25]    (331,51) -- (331,131) ;
\draw [color={rgb, 255:red, 155; green, 155; blue, 155 }  ,draw opacity=1 ]   (331,90) .. controls (351.33,73) and (471.33,73) .. (490,89) ;
\draw [color={rgb, 255:red, 155; green, 155; blue, 155 }  ,draw opacity=1 ]   (331,131) .. controls (351.33,114) and (471.33,114) .. (490,130) ;
\draw [color={rgb, 255:red, 155; green, 155; blue, 155 }  ,draw opacity=1 ]   (331,51) .. controls (313.33,67) and (313.33,115) .. (331,131) ;
\draw [color={rgb, 255:red, 155; green, 155; blue, 155 }  ,draw opacity=1 ]   (371,51) .. controls (353.33,67) and (353.33,115) .. (371,131) ;
\draw [color={rgb, 255:red, 155; green, 155; blue, 155 }  ,draw opacity=1 ]   (411,51) .. controls (393.33,67) and (393.33,115) .. (411,131) ;
\draw [color={rgb, 255:red, 155; green, 155; blue, 155 }  ,draw opacity=1 ]   (451,51) .. controls (433.33,67) and (433.33,115) .. (451,131) ;
\draw [color={rgb, 255:red, 208; green, 2; blue, 27 }  ,draw opacity=1 ][line width=2.25]    (331,131) -- (371,131) ;
\draw    (371,131) -- (411,131) ;
\draw [color={rgb, 255:red, 208; green, 2; blue, 27 }  ,draw opacity=1 ][line width=2.25]    (411,131) -- (451,131) ;
\draw  [fill={rgb, 255:red, 0; green, 0; blue, 0 }  ,fill opacity=1 ] (485,130) .. controls (485,127.24) and (487.24,125) .. (490,125) .. controls (492.76,125) and (495,127.24) .. (495,130) .. controls (495,132.76) and (492.76,135) .. (490,135) .. controls (487.24,135) and (485,132.76) .. (485,130) -- cycle ;
\draw  [fill={rgb, 255:red, 0; green, 0; blue, 0 }  ,fill opacity=1 ] (485,90) .. controls (485,87.24) and (487.24,85) .. (490,85) .. controls (492.76,85) and (495,87.24) .. (495,90) .. controls (495,92.76) and (492.76,95) .. (490,95) .. controls (487.24,95) and (485,92.76) .. (485,90) -- cycle ;
\draw  [fill={rgb, 255:red, 0; green, 0; blue, 0 }  ,fill opacity=1 ] (485,51) .. controls (485,48.24) and (487.24,46) .. (490,46) .. controls (492.76,46) and (495,48.24) .. (495,51) .. controls (495,53.76) and (492.76,56) .. (490,56) .. controls (487.24,56) and (485,53.76) .. (485,51) -- cycle ;
\draw    (371,51) -- (371,91) ;
\draw [color={rgb, 255:red, 208; green, 2; blue, 27 }  ,draw opacity=1 ][line width=2.25]    (331,51) -- (490,51) ;
\draw [color={rgb, 255:red, 208; green, 2; blue, 27 }  ,draw opacity=1 ][line width=2.25]    (371,91) -- (371,131) ;
\draw [color={rgb, 255:red, 208; green, 2; blue, 27 }  ,draw opacity=1 ][line width=2.25]    (371,91) -- (411,90) ;
\draw [color={rgb, 255:red, 208; green, 2; blue, 27 }  ,draw opacity=1 ][line width=2.25]    (411,90) -- (411,131) ;
\draw [color={rgb, 255:red, 208; green, 2; blue, 27 }  ,draw opacity=1 ][line width=2.25]    (451,90) -- (451,131) ;
\draw [color={rgb, 255:red, 208; green, 2; blue, 27 }  ,draw opacity=1 ][line width=2.25]    (490,89) -- (490,130) ;
\draw [color={rgb, 255:red, 208; green, 2; blue, 27 }  ,draw opacity=1 ][line width=2.25]    (450,91) -- (490,90) ;
\draw [color={rgb, 255:red, 155; green, 155; blue, 155 }  ,draw opacity=1 ]   (331,51) .. controls (351.33,34) and (471.33,34) .. (490,50) ;
\draw [color={rgb, 255:red, 208; green, 2; blue, 27 }  ,draw opacity=1 ][line width=2.25]    (490,51) .. controls (472.33,67) and (472.33,115) .. (490,131) ;
\draw    (410.5,51) -- (411,90) ;
\draw    (451,51) -- (451,90) ;
\draw    (490,51) -- (490,90) ;
\draw    (331,91) -- (371,91) ;
\draw    (411,90) -- (451,90) ;
\draw    (451,131) -- (491,131) ;

\end{tikzpicture}
    \caption{A Hamilton cycle in the Cartesian product of $C_4 \square C_3$ and $C_5 \square C_3$.}
    \label{fig:cycletimescycle}
\end{figure}

Similar to how the Cartesian product preserves the existence of a perfect matching, the existence of cycles is preserved. That is, if $H_1$ contains a cycle of length $k$, then $H_1 \square H_2$ still contains a cycle of length $k$. Furthermore, the Cartesian product of two cycles contains a Hamilton cycle. In particular, the Cartesian product of two Hamiltonian graphs is again Hamiltonian. This fact may be found in work of Dimakopoulos, Palios and Poulakida \cite{DPP05} and we illustrate one possible construction for small examples in \Cref{fig:cycletimescycle}.

\begin{lemma} \label{lem:cycle}
 Let $C_1, C_2$ be two cycles. Then $C_1 \square C_2$ contains a Hamilton cycle.
\end{lemma}

We extend the lemma above to cycle factors. That is, the product of two graphs, each containing a cycle factor, again contains a cycle factor. Using \Cref{lem:cycle} we make this explicit and derive some information about the length of the cycles in the product.

\begin{lemma} \label{lem:cycletimescycle}
    Let $H_1, H_2$ be two graphs each containing a cycle factor. Let $k_1, k_2$ be the sizes of the smallest cycle in the cycle factor of $H_1, H_2$, respectively. Then $H_1 \square H_2$ contains a cycle factor where the smallest cycle is of length at least $k_1 \cdot k_2$.
\end{lemma}
\begin{proof}
    Let $\{C_{1,1}, ... , C_{1, \ell_1}\}$ be a cycle factor in $H_1$ and $\{C_{2,1},...,C_{2, \ell_2}\}$ be a cycle factor in $H_2$.
    In $H_1 \square H_2$ each vertex is of the form $(v, w)$ for $v \in V(H_1)$ and $w \in V(H_2)$. Thus, we may partition the vertex set of $H_1 \square H_2$ into sets of vertices of the form 
    \[
    V_{i, j}=\{(v_i, w_j) : v_i \in V(C_{1,i}), w_j \in V(C_{2, j})\} \quad \text{for } i \in \{1, ..., \ell_1\}\text{ and } j \in \{1, ..., \ell_2\}.
    \]
    Note that each vertex set $V_{i, j}$ is the vertex set of $C_{1, i} \square C_{2, j}$. In particular, using \Cref{lem:cycle} for each $(i, j)$ there is a cycle covering the vertex set $V_{i, j}$.

    Since the sets $V_{i, j}$ partition the vertex set of $H_1 \square H_2$, these cycles form a cycle factor. Note that the length of the cycle covering $V_{i, j}$ is exactly $|V(C_{1, i})| \cdot |V(C_{2, j})|$, and thus by assumption at least $k_1 \cdot k_2$, as claimed.
\end{proof}

\section{Constructing Hamilton cycles in product graphs} \label{sec:proof}

\subsection{Hamilton cycles in products with a cycle}

While \Cref{lem:cycle} shows that the product of two cycles contains a Hamilton cycle, in the following we prove that the product of a cycle with \emph{any} connected graph of bounded size contains a Hamilton cycle, given that the cycle is long enough.
Note that the main idea behind \Cref{lem:walktimescycle} also appeared in \cite{BP82,DPP05}. Here, we prove a slightly stronger version showing that we can find a Hamilton cycle containing a prescribed edge.

\begin{lemma} \label{lem:walktimescycle}
    Let $C$ be a cycle of length $k$ and let $v \in V(C)$ be any vertex of $C$.
    Let $H$ be any connected graph and let $\{x, y\} \in E(H)$ be any edge of $H$.
    If $k\geq \Delta(H)$, then $C \square H$ contains a Hamilton cycle using the edge $\{(v, x), (v, y)\}$.
\end{lemma}

Let us remark that if $H$ is a tree, then the condition $k \geq \Delta(H)$ is also necessary \cite{BP82}. Indeed, if $H$ is a tree and $v \in V(H)$ is a vertex with $d(v)=\Delta(H)$, then deleting the set of $k$ vertices corresponding to $v$ produces $\Delta(H)$ connected components in $C \square H$. Thus, if $H$ is a tree and $\Delta(H) >k$, then there is no Hamilton cycle in $C \square H$.

\begin{figure}
    \centering

\tikzset{every picture/.style={line width=0.75pt}} 

\begin{tikzpicture}[x=0.75pt,y=0.75pt,yscale=-1,xscale=1]

\draw    (278,91) -- (287,131) ;
\draw    (287,131) -- (257,161) ;
\draw    (287,131) -- (318,161) ;
\draw    (318,161) -- (326,203) ;
\draw [color={rgb, 255:red, 74; green, 144; blue, 226 }  ,draw opacity=1 ][line width=1.5]    (278,91) .. controls (292.33,95.67) and (303.33,119.67) .. (287,131) ;
\draw [shift={(295.13,115.82)}, rotate = 262.65] [fill={rgb, 255:red, 74; green, 144; blue, 226 }  ,fill opacity=1 ][line width=0.08]  [draw opacity=0] (13.4,-6.43) -- (0,0) -- (13.4,6.44) -- (8.9,0) -- cycle    ;
\draw [color={rgb, 255:red, 74; green, 144; blue, 226 }  ,draw opacity=1 ][line width=1.5]    (318,161) .. controls (301.33,161.67) and (289.33,149.67) .. (287,131) ;
\draw [shift={(292.29,147.09)}, rotate = 53.6] [fill={rgb, 255:red, 74; green, 144; blue, 226 }  ,fill opacity=1 ][line width=0.08]  [draw opacity=0] (13.4,-6.43) -- (0,0) -- (13.4,6.44) -- (8.9,0) -- cycle    ;
\draw [color={rgb, 255:red, 74; green, 144; blue, 226 }  ,draw opacity=1 ][line width=1.5]    (287,131) .. controls (300.33,130.67) and (322.33,148.67) .. (318,161) ;
\draw [shift={(313.13,145.41)}, rotate = 226.07] [fill={rgb, 255:red, 74; green, 144; blue, 226 }  ,fill opacity=1 ][line width=0.08]  [draw opacity=0] (13.4,-6.43) -- (0,0) -- (13.4,6.44) -- (8.9,0) -- cycle    ;
\draw [color={rgb, 255:red, 74; green, 144; blue, 226 }  ,draw opacity=1 ][line width=1.5]    (257,161) .. controls (253.33,145.67) and (266.33,130.67) .. (287,131) ;
\draw [shift={(270.03,134.78)}, rotate = 146.22] [fill={rgb, 255:red, 74; green, 144; blue, 226 }  ,fill opacity=1 ][line width=0.08]  [draw opacity=0] (13.4,-6.43) -- (0,0) -- (13.4,6.44) -- (8.9,0) -- cycle    ;
\draw [color={rgb, 255:red, 74; green, 144; blue, 226 }  ,draw opacity=1 ][line width=1.5]    (287,131) .. controls (273.33,120.67) and (265.33,102.67) .. (278,91) ;
\draw [shift={(271.67,105.84)}, rotate = 80.14] [fill={rgb, 255:red, 74; green, 144; blue, 226 }  ,fill opacity=1 ][line width=0.08]  [draw opacity=0] (13.4,-6.43) -- (0,0) -- (13.4,6.44) -- (8.9,0) -- cycle    ;
\draw [color={rgb, 255:red, 74; green, 144; blue, 226 }  ,draw opacity=1 ][line width=1.5]    (326,203) .. controls (312.33,196.67) and (306.33,176.67) .. (318,161) ;
\draw [shift={(311.88,177.03)}, rotate = 88.21] [fill={rgb, 255:red, 74; green, 144; blue, 226 }  ,fill opacity=1 ][line width=0.08]  [draw opacity=0] (13.4,-6.43) -- (0,0) -- (13.4,6.44) -- (8.9,0) -- cycle    ;
\draw [color={rgb, 255:red, 74; green, 144; blue, 226 }  ,draw opacity=1 ][line width=1.5]    (287,131) .. controls (290.33,144.67) and (272.33,161.67) .. (257,161) ;
\draw [shift={(272.84,156.24)}, rotate = 323.06] [fill={rgb, 255:red, 74; green, 144; blue, 226 }  ,fill opacity=1 ][line width=0.08]  [draw opacity=0] (13.4,-6.43) -- (0,0) -- (13.4,6.44) -- (8.9,0) -- cycle    ;
\draw [color={rgb, 255:red, 74; green, 144; blue, 226 }  ,draw opacity=1 ][line width=1.5]    (318,161) .. controls (332.33,165.67) and (342.33,191.67) .. (326,203) ;
\draw [shift={(334.42,187)}, rotate = 264.63] [fill={rgb, 255:red, 74; green, 144; blue, 226 }  ,fill opacity=1 ][line width=0.08]  [draw opacity=0] (13.4,-6.43) -- (0,0) -- (13.4,6.44) -- (8.9,0) -- cycle    ;
\draw  [fill={rgb, 255:red, 0; green, 0; blue, 0 }  ,fill opacity=1 ] (321,203) .. controls (321,200.24) and (323.24,198) .. (326,198) .. controls (328.76,198) and (331,200.24) .. (331,203) .. controls (331,205.76) and (328.76,208) .. (326,208) .. controls (323.24,208) and (321,205.76) .. (321,203) -- cycle ;
\draw  [fill={rgb, 255:red, 0; green, 0; blue, 0 }  ,fill opacity=1 ] (313,161) .. controls (313,158.24) and (315.24,156) .. (318,156) .. controls (320.76,156) and (323,158.24) .. (323,161) .. controls (323,163.76) and (320.76,166) .. (318,166) .. controls (315.24,166) and (313,163.76) .. (313,161) -- cycle ;
\draw  [fill={rgb, 255:red, 0; green, 0; blue, 0 }  ,fill opacity=1 ] (273,91) .. controls (273,88.24) and (275.24,86) .. (278,86) .. controls (280.76,86) and (283,88.24) .. (283,91) .. controls (283,93.76) and (280.76,96) .. (278,96) .. controls (275.24,96) and (273,93.76) .. (273,91) -- cycle ;
\draw  [fill={rgb, 255:red, 0; green, 0; blue, 0 }  ,fill opacity=1 ] (252,161) .. controls (252,158.24) and (254.24,156) .. (257,156) .. controls (259.76,156) and (262,158.24) .. (262,161) .. controls (262,163.76) and (259.76,166) .. (257,166) .. controls (254.24,166) and (252,163.76) .. (252,161) -- cycle ;
\draw  [fill={rgb, 255:red, 0; green, 0; blue, 0 }  ,fill opacity=1 ] (282,131) .. controls (282,128.24) and (284.24,126) .. (287,126) .. controls (289.76,126) and (292,128.24) .. (292,131) .. controls (292,133.76) and (289.76,136) .. (287,136) .. controls (284.24,136) and (282,133.76) .. (282,131) -- cycle ;
\draw   (206.33,126.67) -- (216,126.67) -- (216,135.67) -- (206.33,135.67) -- cycle ;
\draw  [color={rgb, 255:red, 144; green, 19; blue, 254 }  ,draw opacity=1 ] (107.17,110.56) -- (153.1,130.86) -- (108.26,153.97) -- (62.33,133.67) -- cycle ;
\draw  [fill={rgb, 255:red, 0; green, 0; blue, 0 }  ,fill opacity=1 ] (57.33,133.67) .. controls (57.33,130.91) and (59.57,128.67) .. (62.33,128.67) .. controls (65.09,128.67) and (67.33,130.91) .. (67.33,133.67) .. controls (67.33,136.43) and (65.09,138.67) .. (62.33,138.67) .. controls (59.57,138.67) and (57.33,136.43) .. (57.33,133.67) -- cycle ;
\draw  [fill={rgb, 255:red, 0; green, 0; blue, 0 }  ,fill opacity=1 ] (103.26,153.97) .. controls (103.26,151.21) and (105.5,148.97) .. (108.26,148.97) .. controls (111.02,148.97) and (113.26,151.21) .. (113.26,153.97) .. controls (113.26,156.73) and (111.02,158.97) .. (108.26,158.97) .. controls (105.5,158.97) and (103.26,156.73) .. (103.26,153.97) -- cycle ;
\draw  [fill={rgb, 255:red, 0; green, 0; blue, 0 }  ,fill opacity=1 ] (148.1,130.86) .. controls (148.1,128.1) and (150.34,125.86) .. (153.1,125.86) .. controls (155.86,125.86) and (158.1,128.1) .. (158.1,130.86) .. controls (158.1,133.62) and (155.86,135.86) .. (153.1,135.86) .. controls (150.34,135.86) and (148.1,133.62) .. (148.1,130.86) -- cycle ;
\draw  [fill={rgb, 255:red, 0; green, 0; blue, 0 }  ,fill opacity=1 ] (102.17,110.56) .. controls (102.17,107.79) and (104.41,105.56) .. (107.17,105.56) .. controls (109.93,105.56) and (112.17,107.79) .. (112.17,110.56) .. controls (112.17,113.32) and (109.93,115.56) .. (107.17,115.56) .. controls (104.41,115.56) and (102.17,113.32) .. (102.17,110.56) -- cycle ;

\draw  [fill={rgb, 255:red, 0; green, 0; blue, 0 }  ,fill opacity=1 ] (438.33,49.3) .. controls (438.33,46.96) and (440.09,45.07) .. (442.25,45.07) .. controls (444.42,45.07) and (446.17,46.96) .. (446.17,49.3) .. controls (446.17,51.63) and (444.42,53.52) .. (442.25,53.52) .. controls (440.09,53.52) and (438.33,51.63) .. (438.33,49.3) -- cycle ;
\draw  [fill={rgb, 255:red, 0; green, 0; blue, 0 }  ,fill opacity=1 ] (474.34,66.44) .. controls (474.34,64.11) and (476.09,62.22) .. (478.26,62.22) .. controls (480.42,62.22) and (482.18,64.11) .. (482.18,66.44) .. controls (482.18,68.78) and (480.42,70.67) .. (478.26,70.67) .. controls (476.09,70.67) and (474.34,68.78) .. (474.34,66.44) -- cycle ;
\draw  [fill={rgb, 255:red, 0; green, 0; blue, 0 }  ,fill opacity=1 ] (509.49,46.93) .. controls (509.49,44.59) and (511.25,42.7) .. (513.41,42.7) .. controls (515.58,42.7) and (517.33,44.59) .. (517.33,46.93) .. controls (517.33,49.26) and (515.58,51.15) .. (513.41,51.15) .. controls (511.25,51.15) and (509.49,49.26) .. (509.49,46.93) -- cycle ;
\draw  [fill={rgb, 255:red, 0; green, 0; blue, 0 }  ,fill opacity=1 ] (473.49,29.78) .. controls (473.49,27.45) and (475.24,25.56) .. (477.41,25.56) .. controls (479.57,25.56) and (481.33,27.45) .. (481.33,29.78) .. controls (481.33,32.11) and (479.57,34) .. (477.41,34) .. controls (475.24,34) and (473.49,32.11) .. (473.49,29.78) -- cycle ;
\draw  [fill={rgb, 255:red, 0; green, 0; blue, 0 }  ,fill opacity=1 ] (453.33,115.3) .. controls (453.33,112.96) and (455.09,111.07) .. (457.25,111.07) .. controls (459.42,111.07) and (461.17,112.96) .. (461.17,115.3) .. controls (461.17,117.63) and (459.42,119.52) .. (457.25,119.52) .. controls (455.09,119.52) and (453.33,117.63) .. (453.33,115.3) -- cycle ;
\draw  [fill={rgb, 255:red, 0; green, 0; blue, 0 }  ,fill opacity=1 ] (489.34,132.44) .. controls (489.34,130.11) and (491.09,128.22) .. (493.26,128.22) .. controls (495.42,128.22) and (497.18,130.11) .. (497.18,132.44) .. controls (497.18,134.78) and (495.42,136.67) .. (493.26,136.67) .. controls (491.09,136.67) and (489.34,134.78) .. (489.34,132.44) -- cycle ;
\draw  [fill={rgb, 255:red, 0; green, 0; blue, 0 }  ,fill opacity=1 ] (524.49,112.93) .. controls (524.49,110.59) and (526.25,108.7) .. (528.41,108.7) .. controls (530.58,108.7) and (532.33,110.59) .. (532.33,112.93) .. controls (532.33,115.26) and (530.58,117.15) .. (528.41,117.15) .. controls (526.25,117.15) and (524.49,115.26) .. (524.49,112.93) -- cycle ;
\draw  [fill={rgb, 255:red, 0; green, 0; blue, 0 }  ,fill opacity=1 ] (488.49,95.78) .. controls (488.49,93.45) and (490.24,91.56) .. (492.41,91.56) .. controls (494.57,91.56) and (496.33,93.45) .. (496.33,95.78) .. controls (496.33,98.11) and (494.57,100) .. (492.41,100) .. controls (490.24,100) and (488.49,98.11) .. (488.49,95.78) -- cycle ;
\draw  [fill={rgb, 255:red, 0; green, 0; blue, 0 }  ,fill opacity=1 ] (399.33,167.3) .. controls (399.33,164.96) and (401.09,163.07) .. (403.25,163.07) .. controls (405.42,163.07) and (407.17,164.96) .. (407.17,167.3) .. controls (407.17,169.63) and (405.42,171.52) .. (403.25,171.52) .. controls (401.09,171.52) and (399.33,169.63) .. (399.33,167.3) -- cycle ;
\draw  [fill={rgb, 255:red, 0; green, 0; blue, 0 }  ,fill opacity=1 ] (435.34,184.44) .. controls (435.34,182.11) and (437.09,180.22) .. (439.26,180.22) .. controls (441.42,180.22) and (443.18,182.11) .. (443.18,184.44) .. controls (443.18,186.78) and (441.42,188.67) .. (439.26,188.67) .. controls (437.09,188.67) and (435.34,186.78) .. (435.34,184.44) -- cycle ;
\draw  [fill={rgb, 255:red, 0; green, 0; blue, 0 }  ,fill opacity=1 ] (470.49,164.93) .. controls (470.49,162.59) and (472.25,160.7) .. (474.41,160.7) .. controls (476.58,160.7) and (478.33,162.59) .. (478.33,164.93) .. controls (478.33,167.26) and (476.58,169.15) .. (474.41,169.15) .. controls (472.25,169.15) and (470.49,167.26) .. (470.49,164.93) -- cycle ;
\draw  [fill={rgb, 255:red, 0; green, 0; blue, 0 }  ,fill opacity=1 ] (434.49,147.78) .. controls (434.49,145.45) and (436.24,143.56) .. (438.41,143.56) .. controls (440.57,143.56) and (442.33,145.45) .. (442.33,147.78) .. controls (442.33,150.11) and (440.57,152) .. (438.41,152) .. controls (436.24,152) and (434.49,150.11) .. (434.49,147.78) -- cycle ;
\draw  [fill={rgb, 255:red, 0; green, 0; blue, 0 }  ,fill opacity=1 ] (515.33,167.3) .. controls (515.33,164.96) and (517.09,163.07) .. (519.25,163.07) .. controls (521.42,163.07) and (523.17,164.96) .. (523.17,167.3) .. controls (523.17,169.63) and (521.42,171.52) .. (519.25,171.52) .. controls (517.09,171.52) and (515.33,169.63) .. (515.33,167.3) -- cycle ;
\draw  [fill={rgb, 255:red, 0; green, 0; blue, 0 }  ,fill opacity=1 ] (551.34,184.44) .. controls (551.34,182.11) and (553.09,180.22) .. (555.26,180.22) .. controls (557.42,180.22) and (559.18,182.11) .. (559.18,184.44) .. controls (559.18,186.78) and (557.42,188.67) .. (555.26,188.67) .. controls (553.09,188.67) and (551.34,186.78) .. (551.34,184.44) -- cycle ;
\draw  [fill={rgb, 255:red, 0; green, 0; blue, 0 }  ,fill opacity=1 ] (586.49,164.93) .. controls (586.49,162.59) and (588.25,160.7) .. (590.41,160.7) .. controls (592.58,160.7) and (594.33,162.59) .. (594.33,164.93) .. controls (594.33,167.26) and (592.58,169.15) .. (590.41,169.15) .. controls (588.25,169.15) and (586.49,167.26) .. (586.49,164.93) -- cycle ;
\draw  [fill={rgb, 255:red, 0; green, 0; blue, 0 }  ,fill opacity=1 ] (550.49,147.78) .. controls (550.49,145.45) and (552.24,143.56) .. (554.41,143.56) .. controls (556.57,143.56) and (558.33,145.45) .. (558.33,147.78) .. controls (558.33,150.11) and (556.57,152) .. (554.41,152) .. controls (552.24,152) and (550.49,150.11) .. (550.49,147.78) -- cycle ;
\draw  [fill={rgb, 255:red, 0; green, 0; blue, 0 }  ,fill opacity=1 ] (538.33,236.3) .. controls (538.33,233.96) and (540.09,232.07) .. (542.25,232.07) .. controls (544.42,232.07) and (546.17,233.96) .. (546.17,236.3) .. controls (546.17,238.63) and (544.42,240.52) .. (542.25,240.52) .. controls (540.09,240.52) and (538.33,238.63) .. (538.33,236.3) -- cycle ;
\draw  [fill={rgb, 255:red, 0; green, 0; blue, 0 }  ,fill opacity=1 ] (574.34,253.44) .. controls (574.34,251.11) and (576.09,249.22) .. (578.26,249.22) .. controls (580.42,249.22) and (582.18,251.11) .. (582.18,253.44) .. controls (582.18,255.78) and (580.42,257.67) .. (578.26,257.67) .. controls (576.09,257.67) and (574.34,255.78) .. (574.34,253.44) -- cycle ;
\draw  [fill={rgb, 255:red, 0; green, 0; blue, 0 }  ,fill opacity=1 ] (609.49,233.93) .. controls (609.49,231.59) and (611.25,229.7) .. (613.41,229.7) .. controls (615.58,229.7) and (617.33,231.59) .. (617.33,233.93) .. controls (617.33,236.26) and (615.58,238.15) .. (613.41,238.15) .. controls (611.25,238.15) and (609.49,236.26) .. (609.49,233.93) -- cycle ;
\draw  [fill={rgb, 255:red, 0; green, 0; blue, 0 }  ,fill opacity=1 ] (573.49,216.78) .. controls (573.49,214.45) and (575.24,212.56) .. (577.41,212.56) .. controls (579.57,212.56) and (581.33,214.45) .. (581.33,216.78) .. controls (581.33,219.11) and (579.57,221) .. (577.41,221) .. controls (575.24,221) and (573.49,219.11) .. (573.49,216.78) -- cycle ;
\draw [color={rgb, 255:red, 208; green, 2; blue, 27 }  ,draw opacity=1 ][line width=1.5]    (442.25,49.3) -- (457.25,115.3) ;
\draw    (513.41,46.93) -- (528.41,112.93) ;
\draw    (457.25,115.3) -- (403.25,167.3) ;
\draw [color={rgb, 255:red, 208; green, 2; blue, 27 }  ,draw opacity=1 ][line width=1.5]    (528.41,112.93) -- (590.41,164.93) ;
\draw    (492.41,95.78) -- (438.41,147.78) ;
\draw [color={rgb, 255:red, 208; green, 2; blue, 27 }  ,draw opacity=1 ][line width=1.5]    (492.41,95.78) -- (554.41,147.78) ;
\draw [color={rgb, 255:red, 208; green, 2; blue, 27 }  ,draw opacity=1 ][line width=1.5]    (493.26,132.44) -- (439.26,184.44) ;
\draw    (493.26,132.44) -- (559.18,184.44) ;
\draw [color={rgb, 255:red, 208; green, 2; blue, 27 }  ,draw opacity=1 ][line width=1.5]    (528.41,112.93) -- (474.41,164.93) ;
\draw    (519.25,167.3) -- (457.25,115.3) ;
\draw    (590.41,164.93) -- (613.41,233.93) ;
\draw [color={rgb, 255:red, 208; green, 2; blue, 27 }  ,draw opacity=1 ][line width=1.5]    (519.25,167.3) -- (542.26,236.29) ;
\draw [color={rgb, 255:red, 208; green, 2; blue, 27 }  ,draw opacity=1 ][line width=1.5]    (554.41,147.78) -- (577.41,216.78) ;
\draw    (555.26,184.44) -- (578.26,253.44) ;
\draw [color={rgb, 255:red, 208; green, 2; blue, 27 }  ,draw opacity=1 ][line width=1.5]    (477.41,29.78) -- (492.41,95.78) ;
\draw [shift={(484.91,62.78)}, rotate = 257.2] [fill={rgb, 255:red, 208; green, 2; blue, 27 }  ,fill opacity=1 ][line width=0.08]  [draw opacity=0] (13.4,-6.43) -- (0,0) -- (13.4,6.44) -- (8.9,0) -- cycle    ;
\draw    (493.26,132.44) -- (478.26,66.44) ;
\draw [color={rgb, 255:red, 208; green, 2; blue, 27 }  ,draw opacity=1 ][line width=1.5]    (577.41,216.78) -- (613.41,233.93) ;
\draw [color={rgb, 255:red, 208; green, 2; blue, 27 }  ,draw opacity=1 ][line width=1.5]    (613.41,233.93) -- (578.26,253.44) ;
\draw [color={rgb, 255:red, 208; green, 2; blue, 27 }  ,draw opacity=1 ][line width=1.5]    (542.26,236.29) -- (578.26,253.44) ;
\draw [color={rgb, 255:red, 144; green, 19; blue, 254 }  ,draw opacity=1 ]   (577.41,216.78) -- (542.26,236.29) ;
\draw [color={rgb, 255:red, 208; green, 2; blue, 27 }  ,draw opacity=1 ][line width=1.5]    (519.26,167.29) -- (555.26,184.44) ;
\draw [color={rgb, 255:red, 208; green, 2; blue, 27 }  ,draw opacity=1 ][line width=1.5]    (590.41,164.93) -- (555.26,184.44) ;
\draw [color={rgb, 255:red, 144; green, 19; blue, 254 }  ,draw opacity=1 ]   (554.41,147.78) -- (519.26,167.29) ;
\draw [color={rgb, 255:red, 144; green, 19; blue, 254 }  ,draw opacity=1 ]   (554.41,147.78) -- (590.41,164.93) ;
\draw [color={rgb, 255:red, 208; green, 2; blue, 27 }  ,draw opacity=1 ][line width=1.5]    (403.25,167.3) -- (439.26,184.45) ;
\draw [color={rgb, 255:red, 208; green, 2; blue, 27 }  ,draw opacity=1 ][line width=1.5]    (438.41,147.78) -- (403.25,167.3) ;
\draw [color={rgb, 255:red, 208; green, 2; blue, 27 }  ,draw opacity=1 ][line width=1.5]    (438.41,147.78) -- (474.41,164.93) ;
\draw [color={rgb, 255:red, 144; green, 19; blue, 254 }  ,draw opacity=1 ]   (439.26,184.44) -- (474.41,164.93) ;
\draw [color={rgb, 255:red, 208; green, 2; blue, 27 }  ,draw opacity=1 ][line width=1.5]    (457.26,115.29) -- (493.26,132.44) ;
\draw [color={rgb, 255:red, 208; green, 2; blue, 27 }  ,draw opacity=1 ][line width=1.5]    (442.25,49.3) -- (478.26,66.45) ;
\draw [color={rgb, 255:red, 208; green, 2; blue, 27 }  ,draw opacity=1 ][line width=1.5]    (513.41,46.93) -- (478.26,66.44) ;
\draw [color={rgb, 255:red, 208; green, 2; blue, 27 }  ,draw opacity=1 ][line width=1.5]    (477.41,29.78) -- (513.41,46.92) ;
\draw [color={rgb, 255:red, 144; green, 19; blue, 254 }  ,draw opacity=1 ]   (477.41,29.78) -- (442.26,49.29) ;
\draw [color={rgb, 255:red, 144; green, 19; blue, 254 }  ,draw opacity=1 ]   (492.41,95.78) -- (457.26,115.29) ;
\draw [color={rgb, 255:red, 144; green, 19; blue, 254 }  ,draw opacity=1 ]   (492.4,95.78) -- (528.41,112.93) ;
\draw [color={rgb, 255:red, 144; green, 19; blue, 254 }  ,draw opacity=1 ]   (493.26,132.44) -- (528.41,112.93) ;

\draw (370,121) node [anchor=north west][inner sep=0.75pt]   [align=left] {=};
\draw (252,67) node [anchor=north west][inner sep=0.75pt]   [align=left] {$\displaystyle w_{1}=x$};
\draw (300,115) node [anchor=north west][inner sep=0.75pt]   [align=left] {$\displaystyle w_{2}=y$};
\draw (85,88) node [anchor=north west][inner sep=0.75pt]   [align=left] {$\displaystyle v_{1}=v$};
\draw (460,4) node [anchor=north west][inner sep=0.75pt]   [align=left] {$\displaystyle ( v,x)$};

\end{tikzpicture}

    \caption{The Hamilton cycle $\mathcal{H}$ (red) as constructed in \Cref{lem:walktimescycle} for the product of $C_4$ (purple) and a tree on five vertices with its DFS walk (blue).
    }
    \label{fig:walktimescycle}
\end{figure}
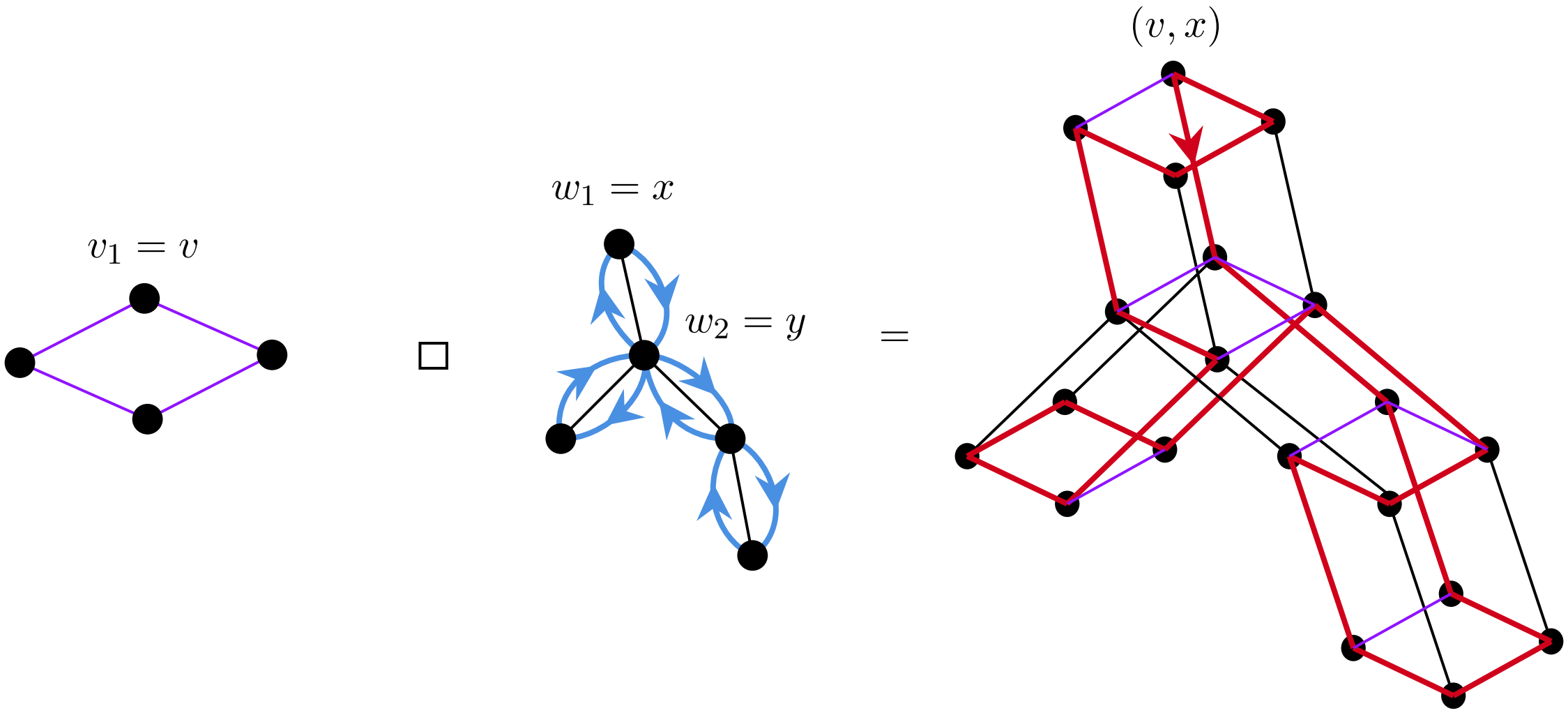

\begin{proof}
    Let $C=(v_1\coloneqq v,...,v_k)$ be a cycle of length $k$ and throughout the proof take the indices for the vertices in $C$ modulo $k$. On $H$ we pick a spanning tree $T$ containing the edge $\{x,y\}$ rooted at $x$. Then consider the closed walk
    \[
        W=(w_1\coloneqq x,w_2 \coloneqq y,\ldots,w_{\ell})
    \]
    obtained by performing a depth-first search of $T$, starting and ending at the root $w_1=w_{\ell}=x$ with its first edge being $(x, y)$. Every edge of $T$ is traversed twice (once in each direction) and every vertex $w_i \in V(T)$ occurs exactly $d_T(w_i)$ times among $(w_1,\ldots,w_{\ell-1})$.
    For each vertex $w \in V(H)$ we check whether its distance from the root $w_1=x$ in $T$ is even or odd. We say a vertex $w$ has \emph{even parity} if the distance from $w_1$ in $T$ is even, and \emph{odd parity} otherwise. With this in mind, we set for any $w_i \in V(T)$
    \[
        \varepsilon(w_i)\coloneqq
        \begin{cases}
            1,&\text{if the distance from $w_1$ to $w_i$ in $T$ is even,}\\
            -1,&\text{if the distance from $w_1$ to $w_i$ in $T$ is odd.}
        \end{cases}
    \]

    We construct a cycle in $C \square H$ by following the walk $W$ in the second coordinate. Start at $(v_1,w_1)$. Suppose that, at the occurrence of $w_j$, the current vertex is $(v_i,w_j)$.
    If $w_j$ is not the last occurrence of $w_j$ in $w_1,\ldots,w_{\ell-1}$, proceed directly to $(v_i,w_{j+1})$.
    If $w_j$ is the last occurrence of $w_j$ in $w_1,\ldots,w_{\ell-1}$, append the vertices
    \[
        (v_{i+\varepsilon(w_j)},w_j),\,
        (v_{i+2\varepsilon(w_j)},w_j),\,
        \ldots,\,
        (v_{i+(k-d_T(w_j))\varepsilon(w_j)},w_j)
    \]
    (recalling that we take indices in the cycle modulo $k$) and then proceed to
    \[
        (v_{i+(k-d_T(w_j))\varepsilon(w_j)},w_{j+1}).
    \]
    That is, once the vertex $w_j$ is visited for the last time in $W$ we traverse the remaining vertices of the cycle in the first coordinate. To determine the direction in which the cycle is traversed, check the parity of $w_j$. If its parity is even, traverse the cycle increasing the indices of $C$ (and wrap around when reaching $v_k$). If the parity is odd, traverse the cycle decreasing the indices of $C$ (and wrap around when reaching $v_1$). Then proceed by changing the second coordinate to $w_{j+1}$ and repeat. See \Cref{fig:walktimescycle} for an illustration.
    
    Every step in this construction is an edge of $C\square T$, and hence an edge of $C\square H$. Whenever a vertex $w_j$ from the walk $W$ appears for the last time in the second coordinate, all remaining vertices of the cycle in the first coordinate are traversed. Here it is crucial that every vertex of $H$ is visited at most $k$ times during the walk $W$ by the assumption that $k \geq \Delta(H) \geq \Delta(T)$.
    In order to make sure that when $w_j$ is visited last all vertices of the form $(v_i, w_j)$ not yet visited can be reached via edges in $C \square H$, the cycle is traversed in different directions depending on the parity of $w_j$. Therefore, whenever $w_j$ is visited for the last time the remaining vertices of the cycle that are still to be visited form a segment of the cycle.
    
    Thus, every vertex of $C\square T$ is visited exactly once. Since $T$ is spanning in $H$, we obtain a Hamilton cycle in $C\square H$.
\end{proof}

The proof above resembles the procedure from \cite{BP82}. We also sketch an alternative viewpoint on \Cref{lem:walktimescycle} based on merging cycles:

Again, fix a spanning tree $T$ of $H$ containing the edge $\{x,y\}$. Note that $\{C \times \{v\}: v \in V(H)\}$ is a cycle factor of $C \square H$. We will merge the cycles along the edges of $T$. Towards this, let $c$ be an edge-coloring of $T$ with $\Delta(H)$ colors that correspond to distinct edges of $C$ (this is possible since $k \geq \Delta(H)$). When choosing $c$ make sure that $c(\{x, y\})=\{v, v'\} \in E(C)$ for the distinguished vertex $v$ (this can always be achieved by permuting the colors). For an edge $\{u, w\}$ of $T$ with edge color $c(\{u, v\})=(v_i, v_{i+1}) \in E(C)$, delete the edges $\{(v_i,u),(v_{i+1},u)\}$ and $\{(v_i,w),(v_{i+1},w)\}$ and add the edges $\{(v_i, u), (v_i, w)\}$ and $\{(v_{i+1}, u), (v_{i+1}, w)\}$. This merges two cycles and since $c$ is an edge-coloring of $T$, each merging step deletes and adds two edges distinct from those considered at any other step. Thus, the merging procedure builds a Hamilton cycle. Furthermore, in the merging step corresponding to edge $\{x,y\}$ the desired edge $\{(v, x), (v, y)\}$ is added to the resulting Hamilton cycle.

From \Cref{lem:walktimescycle} we conclude that \Cref{ex:Hamilton-not-preserved} depends on the fact that $K_3$ is too small (with respect to $\Delta(K_{1,4})=4$). Indeed, if one base graph contains a Hamilton cycle and is large enough (with respect to the other base graphs), then the product is Hamiltonian.

\begin{corollary} \label{cor:Hamiltonicity-preserved}
    Let $m \geq 2$ be a constant and $t \in \mathbb{N}$. For every $i \in [t]$, let $H_i$ be a connected graph with $1<|V(H_i)| \leq m$. Furthermore, let $H^*$ be a graph with $|V(H^*)| \geq m$ that contains a Hamilton cycle. Then, any product of the form $H^* \square (\square_{i=1}^t H_i)$ contains a Hamilton cycle.
\end{corollary}

Utilizing \Cref{lem:walktimescycle} we may extend and strengthen \Cref{lem:cycletimescycle} by looking at the product of a graph $H_1$ with a cycle factor and an arbitrary graph $H_2$ of bounded size. A direct application of \Cref{lem:walktimescycle} yields that the product $H_1 \square H_2$ contains again a cycle factor (provided that the cycles in the cycle factor of $H_1$ are long enough). Using the prescribed edge from \Cref{lem:walktimescycle} we obtain an even stronger statement. That is, we construct a cycle factor in $H_1 \square H_2$ with one cycle less than in $H_1$.

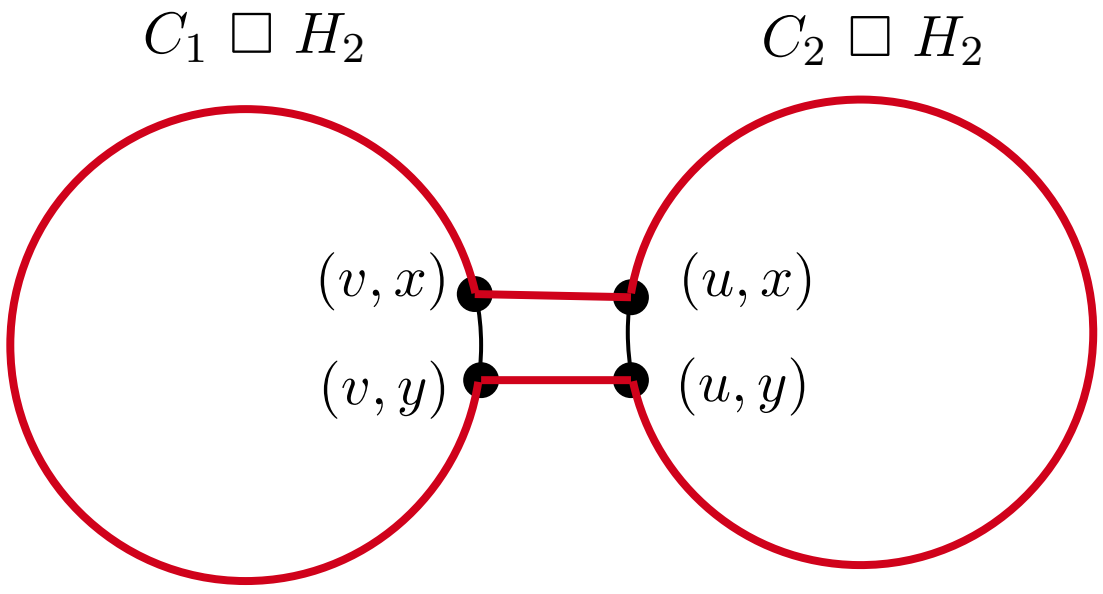
\begin{figure}
    \centering

\tikzset{every picture/.style={line width=0.75pt}} 

\begin{tikzpicture}[x=0.75pt,y=0.75pt,yscale=-1,xscale=1,scale=0.8]

\draw  [color={rgb, 255:red, 0; green, 0; blue, 0 }  ,draw opacity=1 ] (332,143) .. controls (332,102.68) and (364.68,70) .. (405,70) .. controls (445.32,70) and (478,102.68) .. (478,143) .. controls (478,183.32) and (445.32,216) .. (405,216) .. controls (364.68,216) and (332,183.32) .. (332,143) -- cycle ;
\draw  [fill={rgb, 255:red, 0; green, 0; blue, 0 }  ,fill opacity=1 ] (328,132) .. controls (328,129.24) and (330.24,127) .. (333,127) .. controls (335.76,127) and (338,129.24) .. (338,132) .. controls (338,134.76) and (335.76,137) .. (333,137) .. controls (330.24,137) and (328,134.76) .. (328,132) -- cycle ;
\draw  [fill={rgb, 255:red, 0; green, 0; blue, 0 }  ,fill opacity=1 ] (328,158) .. controls (328,155.24) and (330.24,153) .. (333,153) .. controls (335.76,153) and (338,155.24) .. (338,158) .. controls (338,160.76) and (335.76,163) .. (333,163) .. controls (330.24,163) and (328,160.76) .. (328,158) -- cycle ;
\draw  [color={rgb, 255:red, 0; green, 0; blue, 0 }  ,draw opacity=1 ] (138,147) .. controls (138,106.13) and (171.13,73) .. (212,73) .. controls (252.87,73) and (286,106.13) .. (286,147) .. controls (286,187.87) and (252.87,221) .. (212,221) .. controls (171.13,221) and (138,187.87) .. (138,147) -- cycle ;
\draw  [fill={rgb, 255:red, 0; green, 0; blue, 0 }  ,fill opacity=1 ] (279,131) .. controls (279,128.24) and (281.24,126) .. (284,126) .. controls (286.76,126) and (289,128.24) .. (289,131) .. controls (289,133.76) and (286.76,136) .. (284,136) .. controls (281.24,136) and (279,133.76) .. (279,131) -- cycle ;
\draw  [fill={rgb, 255:red, 0; green, 0; blue, 0 }  ,fill opacity=1 ] (281,158) .. controls (281,155.24) and (283.24,153) .. (286,153) .. controls (288.76,153) and (291,155.24) .. (291,158) .. controls (291,160.76) and (288.76,163) .. (286,163) .. controls (283.24,163) and (281,160.76) .. (281,158) -- cycle ;
\draw  [draw opacity=0][line width=1.5]  (285.11,158.53) .. controls (279.59,193.92) and (249.03,221) .. (212.17,221) .. controls (171.39,221) and (138.33,187.87) .. (138.33,147) .. controls (138.33,106.13) and (171.39,73) .. (212.17,73) .. controls (247.35,73) and (276.78,97.66) .. (284.2,130.67) -- (212.17,147) -- cycle ; \draw  [color={rgb, 255:red, 208; green, 2; blue, 27 }  ,draw opacity=1 ][line width=1.5]  (285.11,158.53) .. controls (279.59,193.92) and (249.03,221) .. (212.17,221) .. controls (171.39,221) and (138.33,187.87) .. (138.33,147) .. controls (138.33,106.13) and (171.39,73) .. (212.17,73) .. controls (247.35,73) and (276.78,97.66) .. (284.2,130.67) ;  
\draw [color={rgb, 255:red, 208; green, 2; blue, 27 }  ,draw opacity=1 ][line width=1.5]    (284,131) -- (333,132) ;
\draw [color={rgb, 255:red, 208; green, 2; blue, 27 }  ,draw opacity=1 ][line width=1.5]    (286,158) -- (333,158) ;
\draw  [draw opacity=0][line width=1.5]  (333.03,130.77) .. controls (338.9,95.94) and (369.41,69.59) .. (405.84,70.01) .. controls (446.15,70.47) and (478.45,103.53) .. (477.99,143.84) .. controls (477.53,184.15) and (444.47,216.45) .. (404.16,215.99) .. controls (369.39,215.59) and (340.58,190.95) .. (333.61,158.32) -- (405,143) -- cycle ; \draw  [color={rgb, 255:red, 208; green, 2; blue, 27 }  ,draw opacity=1 ][line width=1.5]  (333.03,130.77) .. controls (338.9,95.94) and (369.41,69.59) .. (405.84,70.01) .. controls (446.15,70.47) and (478.45,103.53) .. (477.99,143.84) .. controls (477.53,184.15) and (444.47,216.45) .. (404.16,215.99) .. controls (369.39,215.59) and (340.58,190.95) .. (333.61,158.32) ;  

\draw (178,41) node [anchor=north west][inner sep=0.75pt]   [align=left] {$\displaystyle C_{1} \ \square \ H_{2}$};
\draw (372,42) node [anchor=north west][inner sep=0.75pt]   [align=left] {$\displaystyle C_{2} \ \square \ H_{2}$};
\draw (232,116) node [anchor=north west][inner sep=0.75pt]   [align=left] {$\displaystyle ( v,x)$};
\draw (233,150) node [anchor=north west][inner sep=0.75pt]   [align=left] {$\displaystyle ( v,y)$};
\draw (346,116) node [anchor=north west][inner sep=0.75pt]   [align=left] {$\displaystyle ( u,x)$};
\draw (345,149) node [anchor=north west][inner sep=0.75pt]   [align=left] {$\displaystyle ( u,y)$};

\end{tikzpicture}

    \caption{Applying \Cref{lem:walktimescycle} for $C_1$ and $C_2$ we obtain two cycles. The two edges connecting them allow to merge them into one red cycle.}
    \label{fig:merging-cycles}
\end{figure}

\begin{lemma} \label{lem:walktimesfactor}
 Let $\ell \geq 2$ and $k \geq 3$ be integers and let $H_1$ be a connected graph containing a cycle factor consisting of $\ell$ cycles, each of length at least $k$. Let $H_2$ be a connected graph of order at least $2$. If $k \geq \Delta(H_2)$, then $H_1 \square H_2$ contains a cycle factor consisting of at most $\ell-1$ cycles of length at least $k$ each.
\end{lemma}
\begin{proof}
    Let $C_1$ be a cycle in the cycle factor of $H_1$. Since $H_1$ is connected, there is another cycle $C_2$ in the cycle factor of $H_1$ such that $C_1$ and $C_2$ are connected by an edge $e=\{v, u\} \in E(H_1)$ for $v \in V(C_1)$ and $u \in V(C_2)$. Note that this edge $e$ is not used in the cycle factor of $H_1$. Fix any edge $\{x, y\} \in E(H_2)$.
    
    We apply \Cref{lem:walktimescycle} to $C_1 \square H_2$ with $v \in V(C_1)$ and $\{x, y\} \in E(H_2)$ and to $C_2 \square H_2$ with $u \in V(C_2)$ and $\{x, y\} \in E(H_2)$. We obtain a Hamilton cycle of $C_1 \square H_2$ using the edge $\{(v, x),(v,y)\}$ and a Hamilton cycle of $C_2 \square H_2$ using the edge $\{(u,x),(u,y)\}$. Furthermore, note that $\{(v,x),(u,x)\}$ and $\{(v,y),(u,y)\}$ are edges of $H_1 \square H_2$. Deleting the edges $\{(v, x),(v,y)\}$ and $\{(u,x),(u,y)\}$ as well as adding the edges $\{(v,x),(u,x)\}$ and $\{(v,y),(u,y)\}$ merges the two cycles, see \Cref{fig:merging-cycles}.
    
    We conclude that there is a cycle in $H_1 \square H_2$ covering all the vertices in $(V(C_1) \cup V(C_2)) \times V(H_2)$.
    Then, applying \Cref{lem:walktimescycle} for the remaining $\ell-2$ cycles in the cycle factor of $H_1$ and $H_2$ yields the existence of a cycle factor in $H_1 \square H_2$ with at most $\ell-1$ cycles, each of them still of length at least $k$.
\end{proof}

\subsection{Proof of \Cref{thm:HC}}

In order to prove \Cref{thm:HC} it remains to combine these lemmas.

\begin{proof}[Proof of \Cref{thm:HC}]
    Recall that for every $i\in [t]$, $H_i$ is a connected, $d_i$-regular graph with $1<|V(H_i)|\le m$ for some constant $m \in \mathbb{N}$. Towards a Hamilton cycle in $G= \square_{i=1}^t H_i$ we subsequently prove that there are $t_1 \leq t_2 \leq t$ such that
    \begin{itemize}
        \item[(1)] Every product of at least $t_1$ base graphs has a cycle factor.
        \item[(2)] The product $\square_{i=1}^{t_2} H_i$ has a cycle factor with cycles of length at least $m$.
    \end{itemize}
    In the final step, we decrease the number of cycles in the cycle factor one by one by considering an additional base graph until we obtain a Hamilton cycle.
    
    \underline{Step (1):} By \Cref{thm:PM} there is a $t_1' \in \mathbb{N}$ such that the product of any subset of $t_1'$ base graphs $H_{i_1}, ..., H_{i_{t_1'}}$ contains a (nearly-)perfect matching. Set
    \[
    t_1= \max\{2 t_1', \lceil \log_3(3m) \rceil\}
    \]
    and consider any subset of $\ell \geq t_1$ base graphs $H_{i_1}, ..., H_{i_{\ell}}$. For parity reasons we distinguish two cases.
    
    First, assume that at least two base graphs under consideration have even order. Noting that the Cartesian product is commutative, we partition the collection of base graphs into two collections of at least $t_1'$ base graphs, each containing a base graph of even order. 
    Then both products over these collections are of even order and by \Cref{thm:PM} they contain a perfect matching. Then, by \Cref{cor:twomatchings} the product $\square_{j=1}^{\ell} H_{i_j}$ contains two disjoint perfect matchings whose union is the desired cycle factor (with cycles of length at least $4$). 

    Otherwise, assume that at most one of the base graphs under consideration has even order. For every base graph of odd order, note that since it is regular it has even degree (by the handshake lemma). But then by the $2$-factor theorem there is a cycle factor (with cycles of length at least three) in any such base graph. Applying \Cref{lem:cycletimescycle} to the product of all base graphs of odd order, we obtain a cycle factor with cycles of length at least $3^{t_1-1} \geq m$. In order to incorporate the base graph $H$ of even order, apply \Cref{lem:walktimescycle} to the product of each cycle with $H$ to obtain a cycle factor (with cycles of length at least $m$) in $\square_{j=1}^{\ell} H_{i_j}$, as desired.
    
    Summarizing, every product of at least $t_1$ of the base graphs contains a cycle factor with cycles of length at least $3$.

    \underline{Step (2):}
    In order to apply \Cref{lem:walktimesfactor}, we need to ensure first that the cycles in the cycle factor are long enough. Note that $\Delta(H_i) <m$ for all $i$.
    So taking $t_2= t_1 \cdot  \lceil \log_3(m) \rceil$, by \Cref{lem:cycletimescycle} we get that $\square_{i=1}^{t_2} H_i$ contains a cycle factor with cycles of length at least $m$, and in particular of length greater than $\Delta(H_i)$ for any $i$. Let $k$ be the number of cycles in such a cycle factor of $\square_{i=1}^{t_2} H_i$ and note that $k$ is bounded (indeed trivially $k \leq \frac{m^{t_2}}{3}$ -- see the remarks after the proof for a better bound).

    Finally, we aim to decrease the number of cycles in the cycle factor step by step, eventually arriving at a single cycle covering all vertices, i.e., a Hamilton cycle.
    That is, apply \Cref{lem:walktimesfactor} repeatedly to reduce the number of cycles in the cycle factor by at least one when taking the product with an additional base graph. Once a Hamilton cycle is present, by \Cref{cor:Hamiltonicity-preserved} it is preserved under the product since at this point the product graph is large enough.
    We conclude that for any $t \geq t_2+k-1$ the product $\square_{i=1}^t H_i$ contains a Hamilton cycle.
\end{proof}

The proof above shows that taking a product graph of dimension
\begin{equation} \label{eq:max-dimension}
    t \geq 4 \lceil \ln m \rceil \lceil \log_3 m \rceil + \left(\frac{m^{4 \lceil \ln m \rceil}}{3}\right)^{\lceil \log_3 m \rceil} -1
\end{equation}
is sufficient in order to find a Hamilton cycle.
Indeed, from \cite{DiGe24} we obtain that $t_1' \geq 2 \ln m$ is enough to guarantee a perfect matching. Then, any cycle factor in a product of $t_1\geq \max\{4 \ln m, \log_3(3m)\}=4 \ln m$ (since $m \geq 2$) of the base graphs has at most $m^{t_1}/3$ cycles (recall that the cycles are of length at least $3$). Applying \Cref{lem:cycletimescycle} up to $\lceil \log_3(m) \rceil$ times gives $k \leq (m^{t_1}/3)^{\lceil \log_3(m) \rceil}$ cycles in the cycle factor of $\square_{i=1}^{t_2} H_i$, resulting in \eqref{eq:max-dimension}.
However, we did not try to optimize the parameters during the proof.

\section{Discussion and Outlook} \label{sec:discussion}

In this work we studied the Cartesian product and showed that high-dimensional products of regular graphs contain a Hamilton cycle. A natural follow-up question is to consider other graph products. Note that the strong product contains the Cartesian product as a subgraph such that our results transfer to this product structure.
However, the direct product (also called tensor product) seems to behave quite differently and it would be interesting to study the properties of high-dimensional direct product graphs, e.g., expansion, existence of perfect matchings, Hamilton cycles. Note that under the tensor product disconnected graphs emerge whenever at least two base graphs are bipartite.

While this paper comprises a structural result on high-dimensional graphs, random substructures are also an intriguing subject of study. In \cite{DiGe24} the authors considered random subgraphs of high-dimensional Cartesian product graphs and showed that the hitting time for the existence of a perfect matching coincides with that of minimum degree one and connectedness. Similarly, we conjecture that the hitting time for the existence of a Hamilton cycle coincides with that of minimum degree two in the random graph process on a high-dimensional regular product graph. \Cref{thm:HC} forms the base for such a conjecture and such a result is known in the special case of the hypercube \cite{condon2024hamiltonicity}.

\subsection*{Acknowledgments}
The author is grateful to Joshua Erde for raising this question. Special thanks to Sahar Diskin for inspiration and many fruitful discussions around this problem. The author would like to thank her supervisor Mihyun Kang for her guidance and advice and Philipp Sprüssel for useful comments on an early version.
This research was funded in part by the Austrian Science Fund (FWF) [10.55776/F1002]. For open access purposes, the authors have applied a CC BY public copyright license to any author accepted manuscript version arising from this submission.

\subsection*{Statement of AI use}
All mathematical ideas, results and proofs have been developed and written by the
author. Chat-GPT 5.6 was only used at the final stage for local improvements of the language of the manuscript.

\printbibliography

@article{CFL09,
title = {Hamiltonicity and pancyclicity of {C}artesian products of graphs},
journal = {Discrete Mathematics},
volume = {309},
number = {22},
pages = {6337-6343},
year = {2009},
note = {},
issn = {0012-365X},
doi = {https://doi.org/10.1016/j.disc.2008.11.024},
url = {https://www.sciencedirect.com/science/article/pii/S0012365X08006687},
author = {Roman Čada and Evelyne Flandrin and Hao Li}
}

@book {HIK11,
    AUTHOR = {Hammack, Richard and Imrich, Wilfried and Klav\v{z}ar, Sandi},
     TITLE = {Handbook of product graphs},
    SERIES = {Discrete Mathematics and its Applications},
   EDITION = {Second},
      PUBLISHER = {CRC Press, Boca Raton, FL},
      YEAR = {2011},
      ISBN = {978-1-4398-1304-1},
   MRCLASS = {05-01 (05C75 05C76 05C90 68R10)},
  MRNUMBER = {2817074},
}

@article{DiGe24,
  title={Perfect matching in product graphs and in their random subgraphs},
  author={Diskin, Sahar and Geisler, Anna},
  journal={preprint arXiv:2404.14020},
  year={2024}
}

@article{CGEK25,
  title={Counting independent sets in expanding bipartite regular graphs},
  author={Collares, Maur{\'\i}cio and Erde, Joshua and Geisler, Anna and Kang, Mihyun},
  journal={preprint arXiv:2503.22255},
  year={2025}
}

@article{DS24,
  title={Isoperimetry in product graphs},
  author={Diskin, Sahar and Samotij, Wojciech},
  journal={Electronic Journal of Combinatorics},
volume={32},
number={3},
  year={2025}
}

@article{BL91,
  title={Edge-isoperimetric inequalities in the grid},
  author={Bollob{\'a}s, B{\'e}la and Leader, Imre},
  journal={Combinatorica},
  volume={11},
  number={4},
  pages={299--314},
  year={1991},
  publisher={Springer}
}

@article{DEKK24,
  title={Isoperimetric inequalities and supercritical percolation on high-dimensional graphs},
  author={Diskin, Sahar and Erde, Joshua and Kang, Mihyun and Krivelevich, Michael},
  journal={Combinatorica},
  volume={44},
  number={4},
  pages={741--784},
  year={2024},
  publisher={Springer}
}

@article{DPP05,
  title={On the {H}amiltonicity of the {C}artesian product},
  author={Dimakopoulos, Vassilios V and Palios, Leonidas and Poulakidas, Athanasios S},
  journal={Information processing letters},
  volume={96},
  number={2},
  pages={49--53},
  year={2005},
  publisher={Elsevier}
}

@article{BP82,
  title={Hamiltonian cycles in the {C}artesian product of a tree and a cycle},
  author={Batagelj, Vladimir and Pisanski, Toma{\v{z}}},
  journal={Discrete Mathematics},
  volume={38},
  number={2-3},
  pages={311--312},
  year={1982},
  publisher={Elsevier}
}

@article{LVES24,
  title={Hamiltonicity of {C}artesian products of graphs},
  author={Ladinek, Irena Hrastnik and Vuki{\'c}evi{\'c}, {\v{Z}}ana Kovijani{\'c} and Erker, Tja{\v{s}}a Paj and {\v{S}}pacapan, Simon},
  journal={Graphs and Combinatorics},
  volume={42},
  number={7},
  year={2026}
}

@article{condon2024hamiltonicity,
  title={Hamiltonicity of random subgraphs of the hypercube},
  author={Condon, Padraig and Espuny D{\'\i}az, Alberto and Gir{\~a}o, Ant{\'o}nio and K{\"u}hn, Daniela and Osthus, Deryk},
  volume={304},
  number={1534},
  year={2024},
  publisher={American Mathematical Society}
}

@book{imrich2008topics,
  title={Topics in graph theory: Graphs and their Cartesian product},
  author={Imrich, Wilfried and Klavzar, Sandi and Rall, Douglas F},
  year={2008},
  publisher={CRC Press}
}

@article{xu2006connectivity,
  title={Connectivity of {C}artesian product graphs},
  author={Xu, Jun-Ming and Yang, Chao},
  journal={Discrete Mathematics},
  volume={306},
  number={1},
  pages={159--165},
  year={2006},
  publisher={Elsevier}
}

@article{chiue1999connectivity,
  title={On connectivity of the {C}artesian product of two graphs},
  author={Chiue, Wen-Sz and Shieh, Bih-Sheue},
  journal={Applied Mathematics and Computation},
  volume={102},
  number={2-3},
  pages={129--137},
  year={1999},
  publisher={Elsevier}
}

@book{DiestelBook,
  author       = {Reinhard Diestel},
  title        = {Graph Theory, 4th Edition},
  series       = {Graduate texts in mathematics},
  volume       = {173},
  publisher    = {Springer},
  year         = {2012},
  isbn         = {978-3-642-14278-9},
  bibsource    = {}
}

@article{ladinek2026hamiltonicity,
  title={Hamiltonicity of {C}artesian products of trees with odd paths},
  author={Ladinek, Irena Hrastnik and Erker, Tjasa Paj and Spacapan, Simon},
  journal={arXiv preprint:2607.09270},
  year={2026}
}

@article{kao2021relation,
  title={The relation between {H}amiltonian and 1-tough properties of the {C}artesian product graphs},
  author={Kao, L. and Weng, C.},
  journal={Graphs and Combinatorics},
  volume={37},
  number={3},
  pages={933--943},
  year={2021},
  publisher={Springer}
}

@article{dirac1952some,
  title={Some theorems on abstract graphs},
  author={Dirac, Gabriel Andrew},
  journal={Proceedings of the London Mathematical Society},
  volume={3},
  number={1},
  pages={69--81},
  year={1952},
  publisher={Oxford University Press}
}

@article{ore1960note,
  title={A note on {H}amiltonian circuits},
  author={Ore, Oystein},
  journal={American Mathematical Monthly},
  volume={67},
  pages={55},
  year={1960}
}

@article{posa1962theorem,
  title={A theorem concerning {H}amilton lines},
  author={P{\'o}sa, Lajos},
  journal={A Magyar Tudomanyos Akademia Matematikai Kutat{\'o} Intezetenek K{\"o}zlem{\'e}nyei},
  volume={7},
  number={1-2},
  pages={225--226},
  year={1962},
  publisher={Akad{\'e}miai Kiad{\'o}}
}

@article{bondy1971large,
  title={Large cycles in graphs},
  author={Bondy, J Adrian},
  journal={Discrete Mathematics},
  volume={1},
  number={2},
  pages={121--132},
  year={1971},
  publisher={Elsevier}
}

@article{chvatal1972hamilton,
  title={On {H}amilton's ideals},
  author={Chv{\'a}tal, V{\'a}clav},
  journal={Journal of Combinatorial Theory, Series B},
  volume={12},
  number={2},
  pages={163--168},
  year={1972},
  publisher={Elsevier}
}

@article{chvatal1972note,
  title={A note on {H}amiltonian circuits.},
  author={Chv{\'a}tal, Vasek and Erd{\"o}s, Paul},
  journal={Discret. Math.},
  volume={2},
  number={2},
  pages={111--113},
  year={1972}
}

\end{document}